\ifdefined\pdfoutput\pdfoutput=1\fi
\documentclass[11pt]{extarticle}

\usepackage[left=1in,right=1in,top=1in,bottom=1.3in]{geometry}
\usepackage{amsmath,amssymb,amsthm,indentfirst,xcolor}
\usepackage[utf8]{inputenc}
\usepackage[english]{babel}
\usepackage{tikz}
\usepackage[breaklinks,backref=page]{hyperref}
\usepackage{cleveref}
\hypersetup{
	colorlinks = true, 
	urlcolor = cyan, 
	linkcolor = teal, 
	citecolor = cyan, 
    pdftitle={Monochromatic degenerate triangles in the max-norm plane}}

\renewcommand*{\backref}[1]{}
\renewcommand*{\backrefalt}[4]{\ifcase #1\relax\or $\uparrow$#2\else $\uparrow$#2\fi}
\let\OLDthebibliography\thebibliography
\renewcommand\thebibliography[1]{%
  \OLDthebibliography{#1}%
  \setlength{\parskip}{0pt}%
  \setlength{\itemsep}{0pt plus 0.3ex}}

\newtheorem{Theorem}{Theorem}
\newtheorem{Corollary}{Corollary}
\newtheorem{Lemma}{Lemma}
\crefname{Theorem}{theorem}{theorems}
\Crefname{Theorem}{Theorem}{Theorems}
\crefname{Corollary}{corollary}{corollaries}
\Crefname{Corollary}{Corollary}{Corollaries}
\crefname{Lemma}{lemma}{lemmas}
\Crefname{Lemma}{Lemma}{Lemmas}

\newcommand{\R}{\mathbb R}
\newcommand{\Z}{\mathbb Z}
\newcommand{\Tr}[3]{\operatorname{T}(#1,#2,#3)}

\title{Monochromatic degenerate triangles in the max-norm plane}
\author{Arsenii Sagdeev\thanks{Karlsruhe Institute of Technology, Karlsruhe, Germany, \href{mailto:sagdeevarsenii@gmail.com}{\tt sagdeevarsenii@gmail.com}.}}
\date{}

\begin{document}
\maketitle

\begin{abstract}
Natalchenko and Sagdeev conjectured that if $a,b$ are coprime positive integers that are different modulo $3$, then every $3$-coloring of the max-norm plane contains a monochromatic triangle with side lengths $a,b,a+b$. We prove this conjecture by showing that such a triangle can already be found on the integer grid. Together with their earlier results, this determines the chromatic number of the max-norm plane with any forbidden triangle. 
\end{abstract}

\noindent
{\small \textbf{AI disclosure.} ChatGPT-6.2 Astra proved the main result on the 9th of December. Prior to that, ChatGPT-6 Astra could prove the statement only in certain ranges (the latest of which was $b\ge6a/5$) via computer-assisted arguments, while earlier models were not successful. ChatGPT-6.2 Astra also generated the earlier version of this manuscript based on the initial, more complicated proof and the author's expository suggestions. In the author's opinion, it managed to capture his  writing style very accurately, so he made only minor modifications to the text.}

\section{Introduction}\label{sec:intro}

For metric spaces $X$ and $S$, let $\chi(X,S)$ denote the least number of colors needed to color $X$ so that no isometric copy of $S$ is monochromatic. Already when $X$ is the Euclidean plane and $S$ consists of just three points, the answer depends on the shape of the triangle. Erd\H{o}s, Graham, Montgomery, Rothschild, Spencer, and Straus~\cite{EGMRSS} observed that an equilateral triangle can be avoided with just two colors and conjectured that every $2$-coloring of the plane contains a monochromatic congruent copy of each non-equilateral triangle, including collinear triples. Recently a complete solution to their conjecture was announced in a github repository~\cite{AI26_2}, which contains no pdf-file with the proof, rather a sketch and a lean-verification code. For partial results towards this conjecture from the pre-AI age, see~\cite{RMS} and the references therein. Here we only mention that Currier, Moore, and Yip~\cite{CMY} proved that every $2$-coloring of the Euclidean plane contains a monochromatic three-term arithmetic progression of any prescribed spacing.

In the present paper we consider the plane with the maximum norm. Write $\R^n_\infty$ for $\R^n$ with the distance $\|x-y\|_\infty=\max_{1\le i\le n}|x_i-y_i|$, and $\Z^2_\infty$ for the integer grid in $\R^2_\infty$ with the induced distance. In high dimensions, Kupavskii and Sagdeev~\cite{KS} proved that $\chi(\R^n_\infty,S)$ grows exponentially with $n$ for every finite metric space $S$ with at least two points. Frankl, Kupavskii, and Sagdeev~\cite{FKSmax} determined the exponential growth rate when $S$ is a finite subset of the line, as well as for certain Cartesian products of such sets. Here our interest is in the exact value in dimension two.

Following Natalchenko and Sagdeev~\cite{NS}, let $\Tr{a}{b}{c}$ denote a three-point metric space with pairwise distances $a,b,c$, where $0<a\le b\le c\le a+b$. A triangle is \emph{degenerate} if $c=a+b$. In the max-norm plane even a degenerate triangle can have noncollinear vertices. For example, $(0,0),(a,0),(a+b,b)$ form a copy of $\Tr{a}{b}{a+b}$. On the other hand, projecting these three points onto the first coordinate recovers the set $\{0,a,a+b\}$. Every copy of the triangle has such a projection onto at least one of the coordinate axes, up to translation and reflection. Indeed, whichever coordinate realizes the distance $a+b$ must change by $a$ and $b$ in the same direction along the two shorter sides. We shall use this observation throughout the proof.

Natalchenko and Sagdeev~\cite[Theorems~1 and~2]{NS} determined $\chi(\R^2_\infty,T)$ for all non-degenerate triangles $T$. Its value is always $2$ or $3$, and they give an arithmetic criterion distinguishing the two possibilities. For a degenerate triangle they proved that the answer is $3$ if $b/a$ is irrational, or if, after scaling, $a$ and $b$ are coprime integers congruent modulo $3$~\cite[Proposition~1]{NS}. To see the role of the congruence in the latter case, color each point $(x,y)$ with any one of the three residues different from both $\lfloor x\rfloor$ and $\lfloor y\rfloor$ modulo $3$. On a coordinate realizing the longest side of the triangle, the three integer parts have distinct residues, since the two gaps are equal and nonzero modulo $3$. Thus the three points cannot all receive the same color.

For coprime $a,b$ in different residue classes, Natalchenko and Sagdeev~\cite[Conjecture~1]{NS} conjectured that four colors are necessary, and verified this for $a+b\le7$. In the present paper, we prove the conjecture in full by a self-contained argument.

\begin{Theorem}\label{th:main}
Let $a<b$ be coprime positive integers such that $a\not\equiv b\pmod 3$. Then
\[
 \chi\bigl(\Z^2_\infty,\Tr{a}{b}{a+b}\bigr)
 =\chi\bigl(\R^2_\infty,\Tr{a}{b}{a+b}\bigr)=4.
\]
\end{Theorem}

The upper bound follows by coloring $(x,y)$ by the parities of $\lfloor x/a\rfloor$ and $\lfloor y/a\rfloor$. Two points at distance $a$ differ by exactly $a$ in some coordinate and hence receive different colors. It remains to show that three colors cannot suffice on the integer grid. In fact the two chromatic numbers in \Cref{th:main} agree for any triangle with integral side lengths. Restriction gives one inequality. For the other, extend a grid coloring to $(x,y)$ by taking the color of $(\lfloor x\rfloor,\lfloor y\rfloor)$. Coordinatewise flooring preserves every integer max-norm distance: a coordinate difference attaining that integer is preserved, and all other differences remain at most that integer.

A dilation of the plane preserves the chromatic number if the forbidden triangle is dilated by the same factor. Combining \Cref{th:main} with \cite[Proposition~1]{NS} therefore gives the full classification.

\begin{Corollary}\label{cor:classification}
Let $0<a\le b$ be real numbers. Then $\chi(\R^2_\infty,\Tr{a}{b}{a+b})$ equals $4$ if $b/a=p/q$ with coprime positive integers $p,q$ such that $p\not\equiv q\pmod3$, and equals $3$ in all other cases.
\end{Corollary}

The same congruence appears in a related packing problem on the integers. For $S=\{0,a,a+b\}$ with $a,b$ coprime positive integers, how densely can one choose integers $t$ so that the translates $t+S$ are pairwise disjoint? The maximum upper density of the set of translation parameters is
\[
 \max\left\{\frac{\lfloor(a+2b)/3\rfloor}{a+2b},
             \frac{\lfloor(2a+b)/3\rfloor}{2a+b}\right\}.
\]
This formula is due to Liu and Zhu~\cite{LZ,LZerr} in the equivalent language of integer distance graphs: two translates overlap precisely when the absolute difference of their translation parameters is $a$, $b$, or $a+b$. Frankl, Kupavskii, and Sagdeev~\cite{FKSpack} gave a direct packing proof. In particular, the density attains its largest possible value $1/3$ precisely when $a\equiv b\pmod3$. In this case $S$ meets each residue class modulo $3$ once, so its translates by $3\Z$ tile $\Z$. Natalchenko and Sagdeev~\cite{NSpack} studied the more general sets whose successive gaps are $k$ copies of $a$ followed by $\ell$ copies of $b$. They gave a lower bound for their packing density and proved that it is exact whenever $k=1$ or $\ell=1$.



\

\noindent\textbf{Proof outline.} Suppose there are 3-colorings of $\Z^2$ avoiding monochromatic copies of $\Tr{a}{b}{a+b}$ and fix one of them. The argument uses monochromatic segments on rows and columns. The length of an integer segment is the distance between its endpoints, so a segment of length $s$ contains $s+1$ points. In \Cref{sec:grid} we show that the arithmetic assumptions force a monochromatic segment of length at least $\min\{b-1,2a-1\}$. In \Cref{sec:3.1} we prove that if $b\le2a$ then every monochromatic segment is of length at most $b-2$, which contradicts the earlier lower bound. This upper bound does not use the arithmetic assumptions of \Cref{th:main}. 
In \Cref{sec:3.2} we suppose instead that $b\ge2a$ and examine vertical monochromatic pairs between two fixed rows at distance $a$ to obtain the desired contradiction. 

\section{Color changes on the integer grid}\label{sec:grid}

Throughout this and the next sections, let $a<b$ be positive integers, put $d=b-a$, and fix a 3-coloring $\varphi$ of $\Z^2$ avoiding monochromatic copies of $T=\Tr{a}{b}{a+b}$. We use the word distance for the max-norm distance. An interval $[s,t]$ stands for the integers from $s$ through $t$, inclusive. Let $M$ be the greatest length of a monochromatic axis-parallel segment. This maximum exists, since a monochromatic segment of length $a+b$ would contain three points with successive gaps $a,b$.

By the projection observation in the introduction, every copy of $T$ can be written, after a translation, reflections in the coordinate axes and possibly an interchange of the axes, as
\begin{equation}\label{eq:copy}
        (0,0),\quad (a,s),\quad (a+b,s+t),
        \qquad |s|\le a,\quad |t|\le b.
\end{equation}
Conversely, every triple of this form is a copy of $T$. In particular, suppose $(x,s)$ and $(x+a,t)$ are red, where $|s-t|\le a$. Each point in either of the segments
\begin{equation}\label{eq:exclude}
  \{x-b\}\times[s-b,s+b],\qquad
  \{x+a+b\}\times[t-b,t+b]
\end{equation}
would complete a red copy of $T$ if it were red. We shall say that the pair \emph{excludes red} from these segments. For a pair in columns at distance $b$, the corresponding exclusion segments are of length $2a$. We shall also use these observations with the roles of the rows and columns interchanged.

\begin{Lemma}\label{lem:matching}
Suppose that, for $i=1,2$, the points $(x,s_i)$ and $(x+a,t_i)$ have the same color and $|s_i-t_i|\le a$. If the two pairs have different colors, then $|s_1-s_2|>d$ and $|t_1-t_2|>d$.
\end{Lemma}
\begin{proof}
If $|s_1-s_2|\le d$, the two intervals in column $x-b$ given by \eqref{eq:exclude} overlap in length at least $2b-d=a+b$. The overlap must have the third color, so it contains a monochromatic copy of $T$. Applying the same argument in column $x+a+b$ proves the second inequality.
\end{proof}

\begin{Lemma}\label{lem:colors}
On two columns at distance $a$, consider the colors appearing in a common height interval of length at most $a$. At most one color appears on both columns in this interval.
\end{Lemma}
\begin{proof}
If the two sets of colors share at least two colors, one set is contained in the other, since there are only three colors. On the column with the smaller set, choose two consecutive points of different colors. Match each to a point of its color on the other column. Both matches have height difference at most $a$, whereas the two chosen heights differ by $1\le d$. This contradicts \Cref{lem:matching}.
\end{proof}

\begin{Lemma}\label{lem:rectangle}
Let $y_0<\cdots<y_m=y_0+a$ be integers with $y_{i+1}-y_i\le d$ for $0\le i<m$. For every integer $x$, the set
\[
        [x,x+a+b]\times\{y_0,\ldots,y_m\}
\]
uses all three colors. In particular, $M\le2a-1$.
\end{Lemma}
\begin{proof}
By translation we may take $x=0$. Suppose only red and blue occur. No color appears in all three columns $0,a,a+b$ among the selected rows. Otherwise, choosing one point of that color on each column gives $T$ by \eqref{eq:copy}, since all the chosen heights are within $a$ of each other. Thus one of these columns is entirely red and another entirely blue. Consider the rectangle between these two columns, interchanging the color names so that the left side is red and the right side is blue.

Draw the vertical grid lines at all integer coordinates in the rectangle, and draw the horizontal lines at the selected heights $y_0,\ldots,y_m$. Mark the midpoint of each edge whose endpoints have different colors. A cell of this grid has zero, two, or four marked sides. If there are two marks, join them by a segment. If there are four, draw two disjoint segments, each joining the marks adjacent to one of the red corners. Orient the segments with red on the left, as in \Cref{fig:cells}. Across a shared edge one segment enters and the other leaves. We therefore obtain oriented paths and closed curves. The endpoints of the paths can lie only on the bottom and top sides, since the vertical sides are monochromatic.

\begin{figure}[htbp]
\centering
\begin{tikzpicture}[x=1.1cm,y=1.1cm]
  \foreach \shift in {0,2,4}{\draw[gray] (\shift,0) rectangle (\shift+1,1);}
  \foreach \x/\y in {0/0,2/0,2/1,4/0,5/1}{\fill[red!70!black] (\x,\y) circle (2.1pt);}
  \foreach \x/\y in {0/1,1/0,1/1,3/0,3/1,4/1,5/0}{\draw[blue!70!black,fill=white,thick] (\x,\y) circle (2.1pt);}
  \draw[->,thick] (.5,0)--(0,.5);
  \draw[->,thick] (2.5,0)--(2.5,1);
  \draw[->,thick] (4.5,0)--(4,.5);
  \draw[->,thick] (4.5,1)--(5,.5);
\end{tikzpicture}
\caption{Joining marked sides of a cell. Filled vertices are red and open vertices are blue. When all four sides are marked, the two segments go around the red corners.}\label{fig:cells}
\end{figure}
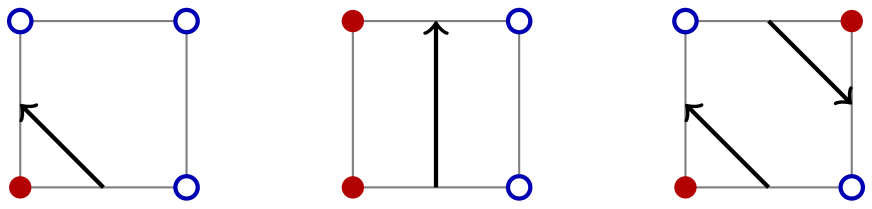

Read the bottom row from left to right. It starts in red and ends in blue, so it has one more red-to-blue change than blue-to-red change. At a red-to-blue change a path enters the rectangle, and at a blue-to-red change one leaves. A path with both ends on the bottom accounts for one change of each kind. It follows that some path enters from the bottom and leaves at the top. Its two endpoint edges both change from red to blue when read from left to right.

Let $h,k$ be the horizontal coordinates of the bottom and top endpoint midpoints of this path. If $|h-k|\le a$, the left endpoints of the two edges form a red pair between rows at distance $a$, and the right endpoints form a blue pair. This contradicts \Cref{lem:matching} with the axes interchanged, because each endpoint edge has length $1\le d$. Hence $|h-k|\ge a+1$, since $h,k$ are half-integers.

Suppose $k>h$. The first and last cells visited by the path have horizontal centers $h,k$, respectively. The path must therefore cross both vertical lines $x=h+\tfrac12$ and $x=h+a+\tfrac12$ from left to right. On both crossed edges the upper endpoint is red and the lower endpoint is blue, since red is on the left of the oriented path. The two blue heights differ by at most $a$, and so do the two red heights, as the whole rectangle has height $a$. But the crossed lines are at distance $a$ and each crossed edge has length at most $d$. This contradicts \Cref{lem:matching}. If $k<h$, use the two crossings from right to left; both crossed edges now have their colors in the reverse order. This proves the first assertion.

For the second, suppose column $0$ is red at all heights from $0$ through $2a$. For each $0\le t\le a$ the red pair at heights $t,t+a$ excludes red throughout $[-b,b]$ on row $t-b$. This gives a rectangle of width $2b\ge a+b$ and height $a$ using at most two colors, contradicting the first assertion with all integer rows selected.
\end{proof}

We next give the arithmetic argument used in both ranges of the proof. 

\begin{Lemma}\label{lem:missing}
If $a,b$ are coprime and $a\not\equiv b\pmod3$, some vertical column uses all three colors.
\end{Lemma}
\begin{proof}
Every column uses at least two colors, since it contains a vertical copy of $T$. Suppose every column uses exactly two, and write $m_x$ for the color missing from column $x$. Both of the other colors occur within distance $a$ of every height on this column. Indeed, an interval of length $2a$ missing either one would be monochromatic, contrary to \Cref{lem:rectangle}.

Consider the columns $x,x+a,x+a+b$. If a color occurred on all three, we could choose a point of that color in the middle column and two more in the outer columns, each within $a$ of the height of the middle point. This would give $T$. Thus $m_x,m_{x+a},m_{x+a+b}$ are all different. The same holds for columns $x,x+b,x+a+b$. Comparison gives $m_{x+a}=m_{x+b}$ for every $x$, so $d$ is a period of the sequence $(m_x)_{x\in\Z}$. It follows that $m_x,m_{x+a},m_{x+2a}$ are also all different. The next such triple starts with $m_{x+a},m_{x+2a}$, so $m_{x+3a}=m_x$. Since $\gcd(d,a)=\gcd(b,a)=1$ and $3\nmid d$, we have $\gcd(d,3a)=1$. Thus the periods $d$ and $3a$ force the sequence to be constant, a contradiction.
\end{proof}

\begin{Lemma}\label{lem:long}
Under the arithmetic assumptions of \Cref{th:main}, we have $M\ge\min\{b-1,2a-1\}$.
\end{Lemma}
\begin{proof}
Suppose that $M$ is smaller than both quantities. On two columns at distance $b$, at most one color is common over any height interval of length $b$. Indeed, if two colors were common, the argument of \Cref{lem:colors} would give two consecutive points of different colors on one column, each matched to a point of its color on the other. The exclusion intervals beyond the first column now have radius $a$, and their overlap has length $2a-1>M$. The third color would fill this overlap.

Every vertical interval of length $b-1$ uses at least two colors. Hence an interval of length $b$ on a column uses exactly two: if it used three, it would share two with the column $b$ away. Shift the interval up by one. The overlap has length $b-1$, so both colors already occur there and the set of colors cannot change. It follows that each entire column uses exactly two colors, contradicting \Cref{lem:missing}.
\end{proof}

\section{Proof of \texorpdfstring{\Cref{th:main}}{Theorem 1}}\label{sec:proof}
\subsection{The case \texorpdfstring{$a<b\le2a$}{a < b <= 2a}} \label{sec:3.1}

In this case $d=b-a$ satisfies $1\le d\le a$. By \Cref{lem:rectangle}, a monochromatic segment has length at most $2a-1$. We first determine some points whose colors are forced to differ from the color of a segment of exactly this length.

\begin{Lemma}\label{lem:short-segment}
If all points $(0,y)$ with $1-a\le y\le a$ are red, then none of the points $(x,h)$ with
\[
   x\in\{-b,-a,a,b\},\qquad 1-d\le h\le d
\]
is red.
\end{Lemma}
\begin{proof}
For $1-a\le s\le 0$, the red points $(0,s)$ and $(0,s+a)$ exclude red at every horizontal coordinate in $[-b,b]$ on rows $s-b$ and $s+a+b$. Thus, over $[-b,b]$, red is absent on all rows in the two intervals
\[
                     [1-a-b,-b]\qquad\text{and}\qquad[b+1,a+b].
\]
Fix $t\in[1-b,-a]$ and put $u=t+a+b$, so $u\in[a+1,b]$. We claim that on each of rows $t$ and $u$ there is a red point with horizontal coordinate in $[-a,b]$.

For row $t$, apply \Cref{lem:rectangle} to the horizontal interval $[-a,b]$ and the rows
\[
                         [t-a,-b]\cup\{t\}.
\]
The width is $a+b$, the total height is $a$, and the gap from row $-b$ to row $t$ is $t+b\le d$. All rows from $t-a$ through $-b$ belong to the first interval on which we excluded red. Since the selected rows together use all three colors, red must occur on row $t$. For row $u$, take the same horizontal interval and the rows $\{u\}\cup[b+1,u+a]$. The gap $b+1-u$ is at most $d$, and all the rows after $u$ belong to the second interval on which we excluded red. This proves the claim.

Choose such red points $(p,t)$ and $(q,u)$. If $p\in[-a,a]$, then the first point, $(0,t+a)$, and the second point form a red copy of $T$. Indeed, $t+a\in[1-d,0]$ is on the given red segment, and the horizontal displacements are at most $a$ and $b$, respectively. Likewise, if $q\in[-a,a]$, use $(0,t+b)$ as the middle point, with $t+b\in[1,d]$. We conclude that $p,q\in[a+1,b]$.

Both $a$ and $b$ are within distance $d\le a$ of each of $p,q$. Hence, for $x=a$ or $x=b$, either of the points $(x,t+a)$ and $(x,t+b)$ would complete a copy of $T$ with $(p,t),(q,u)$. Neither can be red. As $t$ runs from $1-b$ to $-a$, its translates $t+a$ and $t+b$ cover $[1-d,0]$ and $[1,d]$, respectively. Reflection in the vertical axis gives the same conclusion for $x=-a,-b$.
\end{proof}

\begin{Lemma}\label{lem:short-change}
If $(d,0)$ and $(d,1)$ have different colors, then every point $(0,h)$ with $1-d\le h\le d$ has one of these two colors.
\end{Lemma}
\begin{proof}
Say that $(d,0)$ is blue, $(d,1)$ is green, and $(0,h)$ is red. Consider the two vertical segments in \Cref{fig:change}:
\[
             \{-a\}\times[h-a,h+a],
             \qquad \{b\}\times[1-a,a].
\]
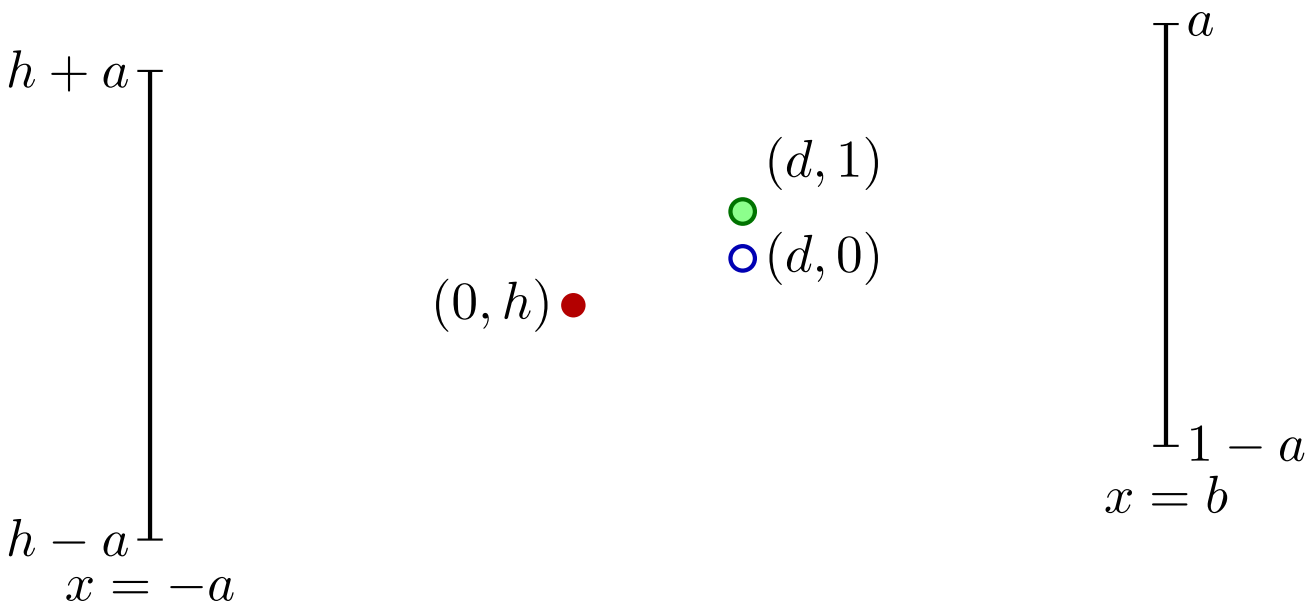
\begin{figure}[htbp]
\centering
\begin{tikzpicture}[x=0.56cm,y=0.31cm,font=\small]
  \draw[thick] (-5,-6)--(-5,4) (7,-4)--(7,5);
  \foreach \x/\y in {-5/-6,-5/4,7/-4,7/5}{\draw (\x-.15,\y)--(\x+.15,\y);}
  \node[left] at (-5,4) {$h+a$}; \node[left] at (-5,-6) {$h-a$};
  \node[right] at (7,5) {$a$}; \node[right] at (7,-4) {$1-a$};
  \fill[red!70!black] (0,-1) circle (2.3pt) node[left,black] {$(0,h)$};
  \draw[blue!70!black,fill=white,thick] (2,0) circle (2.3pt) node[right,black] {$(d,0)$};
  \draw[green!45!black,fill=green!45!white,thick] (2,1) circle (2.3pt) node[above right,black] {$(d,1)$};
  \node[below] at (-5,-6.2) {$x=-a$}; \node[below] at (7,-4.2) {$x=b$};
\end{tikzpicture}
\caption{The two segments in \Cref{lem:short-change}. For two points of the same color, one on each segment, the third point of that color in one of the two middle columns would complete the triangle.}\label{fig:change}
\end{figure}

No color occurs on both segments. To see this, take a point from each segment, at heights $s$ and $t$, respectively. If both were red, they would form a red copy of $T$ with $(0,h)$, since $|s-h|\le a$ and $|t-h|\le b$. If both were blue, use $(d,0)$ as the middle point, and if both were green, use $(d,1)$. In these last two cases the horizontal gaps are $b,a$. The bounds $1-d\le h\le d$ give $[h-a,h+a]\subseteq[1-b,b]$, so $s$ is within $b$ of both $0$ and $1$. Similarly $t\in[1-a,a]$ is within $a$ of both heights.

The segment in column $-a$ has length $2a>M$, so it uses at least two colors. The segment in column $b$ therefore has just one color. Translate \Cref{lem:short-segment} to column $b$. It excludes this color from $(0,h)$, $(d,0)$, and $(d,1)$, since their horizontal distances from column $b$ are $b,a,a$ and their heights lie in $[1-d,d]$. These three points have three different colors, a contradiction.
\end{proof}

Consider a grid square of side $d$. Whenever two consecutive points on one side have different colors, every point on the opposite side has one of these colors. Indeed, if the side is vertical and the two heights are $s,s+1$ with $0\le s\le d-1$, then $[s+1-d,s+d]$ contains the whole interval $[0,d]$. The assertion follows by translating and, if necessary, reflecting or rotating \Cref{lem:short-change}.

In particular, the four corners of this square use at most two colors. Otherwise one color occurs twice, and we can choose two opposite sides so that each has one corner of the repeated color and one of the other two colors. Write their endpoint colors as red and blue on the first side, and red and green on the second. Starting at the blue corner of the first side, take the first edge across which the color changes. One end is blue, yet the two endpoint colors of this edge must include both red and green from the opposite side. This is impossible.

The four corners of a $d$-by-$1$ rectangle also use at most two colors. If a side of length $1$ has different endpoint colors, \Cref{lem:short-change} gives these same two choices at both opposite corners. If both such sides are monochromatic, the assertion is immediate.

Identify the colors with the residues modulo $3$. For colors $i,j$, let $\delta(i,j)$ be the representative of $j-i$ in $\{-1,0,1\}$. To a directed unit edge from $v$ to $w$ assign the increment $\delta(\varphi(v),\varphi(w))$. Whenever $k,i,j$ use at most two colors, we have
\begin{equation}\label{eq:short-increment}
                 \delta(i,j)=\delta(k,j)-\delta(k,i).
\end{equation}
Indeed, either $i=j$ or one of them equals $k$, and $\delta(j,i)=-\delta(i,j)$.

\begin{Lemma}\label{lem:short-sum}
On every horizontal or vertical segment of length $d$, the sum of the directed unit increments equals the increment between its endpoint colors.
\end{Lemma}
\begin{proof}
Take the segment as one side of a square of side $d$. Write $i_0,\ldots,i_d$ for the successive colors on it, and let $k$ be the color of a corner on the opposite side. If $i_j\ne i_{j+1}$, the observation following \Cref{lem:short-change} gives $k\in\{i_j,i_{j+1}\}$. Thus \eqref{eq:short-increment} applies to each unit edge, and summing gives
\[
           \sum_{j=0}^{d-1}\delta(i_j,i_{j+1})
               =\delta(k,i_d)-\delta(k,i_0).
\]
The three colors $k,i_0,i_d$ occur at corners of the square and therefore take at most two values. Applying \eqref{eq:short-increment} once more gives $\delta(i_0,i_d)$, as required.
\end{proof}

Let $W(x,y)$ be one third of the sum of the increments around the unit square with lower left corner $(x,y)$, traversed counterclockwise. This is an integer, since the increments around a closed path sum to zero modulo $3$.

\begin{Lemma}\label{lem:zero-winding}
If $M\ge b-1$, then $W(x,y)=0$ for every $(x,y)\in\Z^2$.
\end{Lemma}
\begin{proof}
First consider a rectangle of width $d$ and height $1$. By \Cref{lem:short-sum}, the sums along its long sides are the increments between their endpoint colors. Its corners use at most two colors, so these four increments sum to zero by \eqref{eq:short-increment}. Adding the boundary sums of the $d$ unit squares in the rectangle gives the same result, since every internal edge is traversed in both directions. Rotating the rectangle gives the second of the identities
\[
       \sum_{i=0}^{d-1}W(x+i,y)=0,\qquad
       \sum_{j=0}^{d-1}W(x,y+j)=0.
\]
Subtract the first identity at $(x+1,y)$ from the one at $(x,y)$ to obtain $W(x+d,y)=W(x,y)$. Similarly $W(x,y+d)=W(x,y)$.

If $d=1$, either sum already gives the assertion. Suppose $d\ge2$. Since $M\ge b-1$, we can translate and rotate a monochromatic segment so that $\{0\}\times[0,b-1]$ is red. For every $t\in[0,d-1]$, its points at heights $t,t+a$ exclude red throughout $[-b,b]$ on row $t-b$. The rectangle
\[
                          [-b,b]\times[-b,-b+d-1]
\]
therefore uses at most two colors. Its unit squares have zero boundary sum by \eqref{eq:short-increment}. This gives $d-1$ consecutive zero values of $W$ in each of $2b$ consecutive columns. In each such column the next value is also zero, since the sum of $d$ consecutive values is zero. Periodicity in the vertical direction now gives zero at every height in these columns. Finally $2b\ge d$, so periodicity in the horizontal direction gives zero in every column.
\end{proof}

Suppose that $W(x,y)=0$ for every $(x,y)\in\Z^2$. We first associate an integer
height $H(v)$ with each grid vertex $v$. Choose $H(0,0)$ to represent
$\varphi(0,0)$ modulo $3$. To obtain $H(v)$, start with $H(0,0)$ and add the signed increments along a grid path from $(0,0)$ to $v$. The sum does not depend on the
path. Indeed, interchanging a horizontal step and a vertical step leaves the
sum unchanged, since the increments around their unit square sum to zero.
An edge followed by its reverse also contributes zero. By these operations
any path can be reduced to the one that first moves horizontally to the
required column and then vertically to $v$. In particular,
\[
   H(v)\equiv \varphi(v)\pmod 3,\qquad |H(v)-H(w)|\le 1
   \quad\text{whenever $v,w$ are adjacent grid vertices.}
\]

We extend $H$ to the plane. If a unit square uses at most two colors, its four heights lie in a pair of consecutive integers, and we draw either diagonal. 
If a square uses all three colors, the repeated color must occupy a diagonal. Otherwise, going around the square would give one zero increment and three increments of the same sign, so their sum would not be equal to 0, a contradiction. The vertices of the repeated color have equal heights, since the increments along either two-edge path between them cancel. We draw their common diagonal. After these choices the heights on each triangle lie in a pair of consecutive integers. Extend $H$ affinely on each triangle.

Fix an integer $k$ and consider the points of the plane with height
$k+\tfrac12$. In each triangle they form either the empty set or a segment
joining two edge midpoints. Each such segment has heights greater than
$k+\tfrac12$ on one side and smaller heights on the other. The segments join
in pairs across the edges of the triangles, forming polygonal curves with no
branches or endpoints. We orient each curve so that the greater heights are on
its left. Any bounded box meets only finitely many of the segments, even when
all values of $k$ are considered, since each triangle contributes at most one.

\begin{Lemma}\label{lem:level-diameter}
Each of these curves is a simple closed polygon. The closed region it encloses
has maximum-norm diameter at most $a+1$.
\end{Lemma}
\begin{proof}
Follow a curve of height $k+\tfrac12$, recording the center of each unit
square it enters. Each crossing of a side of a unit square by the curve gives a horizontal
or vertical step between two consecutive centers. Consider an axis-aligned auxiliary walk formed by these steps, see \Cref{fig:level-crossings}. Note that an eastward step of the auxiliary walk crosses a vertical grid edge whose lower endpoint has height $k$ and
whose upper endpoint has height $k+1$, since the greater heights are on the
left. Hence all eastward steps cross edges with the same ordered pair of colors
when read from bottom to top, since the height of a vertex uniquely determines its color.
The same holds for two westward steps, with the order reversed.

The horizontal span of a finite part of this auxiliary walk is the difference between
the largest and smallest first coordinates of its centers. Define its vertical
span in the same way. Starting from one center, suppose there is a first step
at which either span reaches $a+1$. By interchanging the coordinates if
necessary, assume it is the horizontal span. The last step was horizontal, so
the vertical span is still at most $a$. Write $u-\frac{1}{2}$ and $u+a+\frac{1}{2}$ for the first
coordinates of the extreme centers, $u \in \Z$. Between visits to these two centers the
auxiliary walk must cross the vertical lines
\[
       x=u \qquad\text{and}\qquad x=u+a
\]
in the same direction, eastward if it visits the left extreme first and
westward otherwise. Both lines have integer first coordinate. The two crossed
vertical edges are therefore in columns $a$ apart, and the second coordinates
of their midpoints differ by at most $a$ (see \Cref{fig:level-crossings}). Their ordered pairs
of colors agree, contrary to \Cref{lem:matching}.

\begin{figure}[htbp]
\centering
\begin{tikzpicture}[x=0.82cm,y=0.82cm]
  \draw[step=1,gray!45,thin] (0,0) grid (5,3);
  \foreach \x/\y in {0/0,1/0,2/2,3/2,4/2}
    \draw[gray!65,thin,dashed] (\x,\y) -- ++(1,1);
  \foreach \x/\y in {1/1,2/1}
    \draw[gray!65,thin,dashed] (\x,\y+1) -- ++(1,-1);
  \draw[thick,gray!80] (0,.5) -- (1,.5) -- (1.5,1)
        -- (1.5,1.5) -- (2.5,1.5) -- (2.5,2)
        -- (3,2.5) -- (5,2.5);
  \draw[->,thick] (.18,.5) -- (.9,.5);
  \draw[->,thick] (3.6,2.5) -- (4.32,2.5);
  \draw[<->] (1,-.28) -- node[below] {$a$} (4,-.28);
  \begin{scope}[xshift=5.248cm]
    \draw[step=1,gray!45,thin] (0,0) grid (5,3);
    \draw[very thick] (1,0) -- (1,1) (4,2) -- (4,3);
    \draw[thick,gray!80] (.5,.5) -- (1.5,.5) -- (1.5,1.5)
          -- (2.5,1.5) -- (2.5,2.5) -- (4.5,2.5);
    \draw[->,thick] (.6,.5) -- (1.32,.5);
    \draw[->,thick] (3.6,2.5) -- (4.32,2.5);
    \foreach \x/\y in {.5/.5,1.5/.5,1.5/1.5,2.5/1.5,2.5/2.5,3.5/2.5,4.5/2.5}
      \fill[gray!85] (\x,\y) circle (1.4pt);
    \draw[<->] (1,-.28) -- node[below] {$a$} (4,-.28);
  \end{scope}
\end{tikzpicture}
\caption{A fragment of a level curve (left) and the corresponding auxiliary walk through
square centers (right), illustrated for $a=3$. The two bold edges are crossed
eastward, so both have height $k$ at the bottom and $k+1$ at the top.}
\label{fig:level-crossings}
\end{figure}
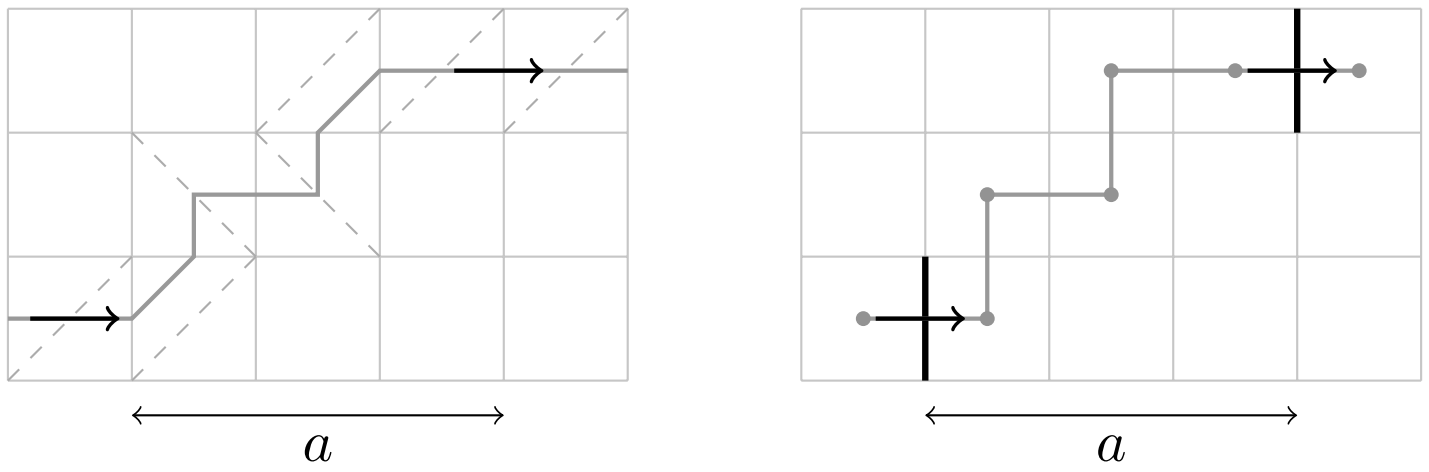

It follows that in each coordinate the span of the auxiliary walk is at
most $a$. The corresponding closed unit squares fit in a rectangle of side
lengths at most $a+1$. Inside this rectangle there are only finitely many
level segments. The level segments have disjoint interiors, and each endpoint belongs to exactly two segments, so the level curve
is a simple closed polygon. Its interior lies in the same rectangle.
\end{proof}

\begin{Lemma}\label{th:segment}
If $a< b \le 2a$, then $M\le b-2$.
\end{Lemma}
\begin{proof}
Suppose, to the contrary, that there is a monochromatic axis-parallel segment
of length $b-1$. By \Cref{lem:zero-winding}, $W(x,y)=0$ for every $(x,y)\in\Z^2$,
so the preceding construction applies. We show that there is an integer $K$
which occurs as a height in \emph{every} vertical grid interval of length $2a$.

For each level polygon $J$, let $\epsilon_J=1$ if its higher side lies inside
$J$, and let $\epsilon_J=-1$ otherwise. Passing from outside to inside $J$
changes the integer height on a crossed grid edge by $\epsilon_J$. Accordingly
consider, for each grid vertex $v$, the integer
\[
     H(v)-\sum_{J:\,v\text{ is inside }J}\epsilon_J .
\]
The sum is finite since every polygon enclosing $v$ lies in the box of radius
$a+1$ about $v$ by \Cref{lem:level-diameter}, and this box meets only
finitely many level segments. The displayed integer is the same at the two
ends of any unit grid edge. If the heights agree, the edge crosses no polygon.
If they differ by one, the edge crosses just the polygon at the intervening
half-integer height, and its contribution to the sum changes by exactly the
change in $H$. Since the grid is connected, the displayed integer has a single
value $K$.

In particular, each vertex of height different from $K$ is inside some
level polygon. Choose the outermost polygon enclosing that vertex. Such a
polygon exists since there are only finitely many of them, and they are
nested by the Jordan curve theorem. Two distinct outermost polygons enclose
disjoint closed regions. Two adjacent vertices of heights different from $K$
must therefore be inside the same outermost polygon. Otherwise their edge
would cross one polygon to leave the first region and another to enter the
second, whereas it crosses at most one.

If every vertex of a vertical grid interval has height different from $K$,
all its vertices are therefore inside a single polygon. Its endpoints are strictly inside
the polygon's bounding rectangle, so its length is strictly less than
$a+1\le 2a$. This proves the claimed occurrence of height $K$.

Choose a vertex $(x,y)$ of height $K$. In each of the columns $x-a$ and
$x+b$ we can now choose a vertex of the same height with second coordinate in
$[y-a,y+a]$. The three vertices have color $K\bmod 3$. In order of increasing
first coordinate their horizontal gaps are $a,b$, and each vertical
displacement from the middle vertex is at most $a$. They form a monochromatic
copy of $T$, the required contradiction.

We emphasize that this proof uses neither the assumption that $a$ and $b$ are coprime nor that $a\not\equiv b\pmod 3$.
\end{proof}

Under the assumptions of \Cref{th:main}, \Cref{lem:long} gives $M\ge b-1$, while \Cref{th:segment} gives $M \le b-2$. This contradiction shows that there is no 3-coloring of $\Z^2$ avoiding monochromatic copies of $\Tr{a}{b}{a+b}$, which proves \Cref{th:main} in the range $a<b\le 2a$.

\subsection{The case \texorpdfstring{$b\ge2a$}{b >= 2a}} \label{sec:3.2}
We now impose the arithmetic assumptions of \Cref{th:main}. By \Cref{lem:rectangle,lem:long}, we have $M=2a-1$. We first use \Cref{lem:rectangle} to find a second forbidden triangle, namely $\Tr{a}{a}{2a}$.

\begin{Lemma}\label{lem:large-equal}
There is no monochromatic copy of $\Tr{a}{a}{2a}$.
\end{Lemma}
\begin{proof}
Suppose that there are three points forming a red copy of $\Tr{a}{a}{2a}$. Without loss of generality, the points are $(0,0),(a,p),(2a,p+q)$, where $|p|,|q|\le a$. The first two points exclude red in column $a+b$ at heights $[p-b,p+b]$, and the last two exclude red in column $2a+b$ at heights $[p+q-b,p+q+b]$. These intervals overlap in length $2b-|q|\ge 2b-a\ge a+b$. Hence a translate of $\{0,a\}\times[0,a+b]$ uses at most two colors. Interchanging the axes, we can apply \Cref{lem:rectangle} with just the two rows $0,a$, since $a\le d$. This gives a contradiction.
\end{proof}

Consider two monochromatic vertical pairs between the same two rows at distance $a$. If their colors differ and their columns are at distance $D\le 2b-2a$, their exclusions on the row $b$ above their upper ends overlap in length $2b-D\ge 2a$. This would give a monochromatic segment longer than $M$. Thus pairs of different colors satisfy
\begin{equation}\label{eq:large-close}
                       D>2b-2a.
\end{equation}

In fact, $M<b-a$. Otherwise, by symmetry, we may assume that $(0,y)$ is red for all $0\le y\le b-a$. The red pair at heights $0,a$ excludes red from $[-a,a]\times\{-a\}$ by \Cref{lem:large-equal}. The red pair at heights $b-2a,b-a$ excludes red from $[-b,b]\times\{-2a\}$ to avoid $T$. In particular, the six points
\[
             \{-a,0,a\}\times\{-2a,-a\}
\]
use only blue and green. No color occurs in all three columns among these six points, since choosing a point of that color in each would give a monochromatic $\Tr{a}{a}{2a}$. Thus one of the three vertical pairs is blue and another is green. Their horizontal separation is at most $2a\le 2b-2a$, contrary to \eqref{eq:large-close}. Since $M=2a-1$, the inequality $M<b-a$ gives $b\ge 3a$.

\begin{Lemma}\label{lem:large-gaps}
Fix two rows at distance $a$. Among any $b+2a$ consecutive columns, there is one whose two points on these rows have the same color.
\end{Lemma}
\begin{proof}
Suppose instead that the two points in each column $x\in[0,b+2a-1]$ have different colors, and write $m_x$ for the color they omit. If $x,x+a,x+2a$ belong to this interval, their missing colors are all distinct. Otherwise a color would occur in all three columns, giving a monochromatic $\Tr{a}{a}{2a}$ by selecting a point of that color on each. Along each residue class modulo $a$, the missing colors therefore repeat in cycles of three. Each residue class is represented at least three times, so $m$ extends to a $3a$-periodic sequence $g$ on $\Z$ such that $g_x,g_{x+a},g_{x+2a}$ are distinct for every $x$.

For $0\le r<a$, the columns of both triples
\[
   (r,r+a,r+a+b),\qquad (r,r+b,r+a+b)
\]
belong to $[0,b+2a-1]$. Each triple again has three distinct missing colors, this time by avoidance of $T$. They have the same first and last columns, so their middle columns omit the same color, giving $g_{r+a}=g_{r+b}=g_{r+a+d}$. Comparing the first triple with $(r,r+a,r+2a)$ similarly gives $g_{r+2a}=g_{r+a+b}=g_{r+2a+d}$. The triples with step $a$ starting at $r$ and at $r+d$ now agree in their last two missing colors, so their first missing colors agree as well. As $r$ runs from $0$ to $a-1$, these equalities give $g_x=g_{x+d}$ on all residues modulo $3a$. Since $\gcd(d,3a)=1$, the sequence must be constant, a contradiction.
\end{proof}

\begin{Lemma}\label{lem:large-agree}
All monochromatic vertical pairs between two fixed rows at distance $a$ have the same color.
\end{Lemma}
\begin{proof}
Suppose two consecutive monochromatic pairs have different colors. By symmetry, take a red pair in column $0$ and a blue pair in column $D$, on rows $0,a$. Every column strictly between them uses two colors on these rows. By \eqref{eq:large-close}, \Cref{lem:large-gaps}, and $b\ge3a$, we have
\[
      a+b\le 2b-2a<D\le b+2a\le 2b-a.
\]
On each of the two outer rows $-b,a+b$, the red pair excludes red from $[-b,b]$ and the blue pair excludes blue from $[D-b,D+b]$. Hence $[D-b,b]$ is green on both rows. It contains $b-a$ and $b$. On either row these two green points exclude green in column $-a$ by avoidance of $T$, and in column $b-2a$ by \Cref{lem:large-equal}. Both columns lie in $[-b,b]$, so the four points
\[
             \{-a,b-2a\}\times\{-b,a+b\}
\]
are blue.

We claim that neither point of column $a+b$ on rows $0,a$ is blue. Indeed, the points
\[
             (b-2a,-b),\quad (a+b,0),\quad (D,a)
\]
form a copy of $T$, since their successive vertical differences are $b,a$ and their horizontal differences are $3a\le b$ and $D-(a+b)\le a$. Its two outer points are blue, so the middle one is not, as claimed. Reflecting these three points across the line $y=a/2$ proves the claim for $(a+b,a)$ as well.

The columns $b-a,b,a+b$ lie strictly between $0$ and $D$, and their successive gaps are $a,a$. As in \Cref{lem:large-gaps}, their missing colors on rows $0,a$ are all distinct. Since column $a+b$ omits blue there, choose a blue point in each of columns $b-a,b$. If the point in column $b-a$ has height $0$, take $(-a,-b)$ as a third blue point. If it has height $a$, take $(-a,a+b)$ instead. In both cases, these three points form a blue copy of $T$, which gives the desired contradiction.
\end{proof}

Finally, fix any two columns $x,x+a$. By \Cref{lem:large-gaps,lem:large-agree} with the axes interchanged, their monochromatic horizontal pairs all have the same color, and every $b+2a$ consecutive heights contain such a pair. A pair at height $y$ excludes its color from column $x+a+b$ at every height in $[y-b,y+b]$. These intervals cover the column, since the gaps between consecutive pairs are at most $b+2a\le 2b$. Thus every column omits a color. A monochromatic column would contain $T$, so every column uses exactly two colors, contrary to \Cref{lem:missing}.

This contradiction shows that there is no 3-coloring of $\Z^2$ avoiding monochromatic copies of $\Tr{a}{b}{a+b}$, which proves \Cref{th:main} in the range $b\ge 2a$. Together with the first case and the four-coloring in \Cref{sec:intro}, it completes the proof of \Cref{th:main}.

\section{Concluding remarks} \label{sec:concl}

In the present paper, for all positive integers $a< b$ we determined the minimum number of colors needed to color the plane equipped with the maximum norm such that no copy of the degenerate triangle $\Tr{a}{b}{a+b}$ is monochromatic. Together with the earlier results of Natalchenko and Sagdeev~\cite{NS}, this determines the chromatic number of the plane with any forbidden triangle.

In particular, if $a$ and $b$ are coprime, a 3-coloring of $\Z_{\infty}^2$ avoiding monochromatic copies of $\Tr{a}{b}{a+b}$ exists if and only if $a\equiv b\pmod 3$. We remark that the arguments from this paper can be combined to show that such a coloring must satisfy $M=1$. In other words, it contains 2 points of the same color consecutive in a row or column, but never 3 of them.

Recall a classical result from~\cite{EGMRSS} that a given 2-coloring of the Euclidean plane contains a monochromatic copy of $\Tr{a}{b}{c}$ if and only if it contains a monochromatic copy of an equilateral triangle with side length $a$ or $b$ or $c$. Both directions in fact fail in the maximum norm. Nonetheless, it would be interesting to find the correct maximum norm analogues of this result in case of 2 or even 3 colors. In particular, our \Cref{lem:large-equal} can be viewed as such an analogue as it says that if a 3-coloring of $\Z_{\infty}^2$ contains a monochromatic copy of $\Tr{a}{a}{2a}$, then it also contains a monochromatic copy of $\Tr{a}{b}{a+b}$ for all $b\ge 2a$.

\end{document}